\documentclass{article}
\PassOptionsToPackage{hyphens}{url}
\usepackage{graphicx} 
\usepackage{amsthm}

\usepackage{lmodern}
\DeclareFontFamily{U}{rsfs}{}
\DeclareFontShape{U}{rsfs}{m}{n}{<-> rsfs10}{}

\usepackage{pgfplots}\pgfplotsset{compat=1.17}
\usetikzlibrary{patterns}
\usepackage[english]{babel}

\usepackage[letterpaper,top=2cm,bottom=2cm,left=3cm,right=3cm,marginparwidth=1.75cm]{geometry}

\usepackage{amsmath}
\usepackage{amssymb}
\usepackage{graphicx}
\usepackage{subfigure}
\usepackage{float}
\usepackage{caption}
\usepackage{wrapfig}
\usepackage{longtable}
\usepackage{tikz}
\usepackage{listings}
\usepackage{tikz}
\usepackage{todonotes}
\usepackage{makecell}
\usetikzlibrary{shapes, arrows, positioning, intersections, decorations.pathmorphing}
\usepackage{amsmath,amssymb}
\usepackage{algorithm}
\usepackage{algpseudocode}
\usepackage[most]{tcolorbox}
\usepackage{mathtools,booktabs}
\usepackage{tabularx}
\usepackage{enumitem}
\usepackage{mathrsfs}

\usetikzlibrary{shapes.geometric, arrows}
\usepackage[colorlinks=true, allcolors=blue]{hyperref}
\usepackage{enumitem}

\theoremstyle{plain}
\newtheorem{theorem}{Theorem}[section]
\newtheorem{lemma}[theorem]{Lemma}

\newtheorem{proposition}[theorem]{Proposition}
\theoremstyle{definition}
\newtheorem{definition}[theorem]{Definition}

\numberwithin{equation}{section}
\DeclareMathOperator{\arsinh}{arsinh}
\newcommand{\N}{\mathbb{N}}
\newcommand{\R}{\mathbb{R}}
\newcommand{\C}{\mathbb{C}}
\newcommand{\Z}{\mathbb{Z}}

\newcommand{\renergy}{\Upsilon}
\newcommand{\energy}{\mathcal{E}}
\newcommand{\hol}{\theta}

\usepackage{authblk}
\title{Universal pinning for the cubic lattice Nagumo equation}
\date{}
\author[1]{Hermen Jan Hupkes \thanks{{\tt hhupkes@math.leidenuniv.nl} (corresponding author)}}
\author[2]{Petr Stehl\'{\i}k\thanks{\tt pstehlik@fav.zcu.cz}}
\author[2]{Vladim\'{\i}r \v{S}v\'{\i}gler \thanks{\tt sviglerv@fav.zcu.cz}}
\affil[1]{\small Mathematisch Instituut, Universiteit Leiden, P.O. Box 9512, 2300 RA Leiden, The Netherlands}
\affil[2]{\small Department of Mathematics and NTIS, Faculty of Applied Sciences, University of West Bohemia,\authorcr Univerzitn\'\i~8, 306 14 Plze\v{n}\\ Czech Republic}

\begin{document}
\maketitle
\begin{abstract}
We consider the cubic lattice Nagumo equation and prove that the pinning interval has a positive length for every diffusion coefficient. Our proof proceeds in three steps. First, we show that there is an energy-minimizing front in the balanced case for all diffusion parameters. We then use explicit entire parametrizations of the stable and unstable manifolds to prove that these fronts are isolated. Finally, we prove that the isolated minima persist under small deviations from the balanced cubic bistability.
\end{abstract}

\smallskip
\noindent\textbf{Keywords:} lattice differential equations; Nagumo equation; propagation failure; wave pinning; stationary fronts.

\smallskip
\noindent\textbf{MSC 2020:} 34A33, 37L60, 39A12


\section{Introduction}\label{sec:intro}
We consider the spatially discrete Nagumo equation
\begin{equation}\label{eq:lattice}
 \dot u_i=d(u_{i+1}-2u_i+u_{i-1})+g(u_i;a),\qquad i\in\Z,\quad t>0,
\end{equation}
with the cubic nonlinearity $g(s;a)=s(1-s)(s-a)$ and parameters $(a,d)\in\Omega$, where $\Omega=[0,1]\times(0,\infty)$ is the parameter half-strip. We consider stationary fronts $u:\Z\to[0,1]$ of \eqref{eq:lattice} connecting the constant states zero and one, with limits
\begin{equation}\label{eq:int:limits}
 \lim_{i\to-\infty}u_i=0,\qquad
 \lim_{i\to+\infty}u_i=1.
\end{equation}
For each $d>0$, we define the pinning set
\begin{equation}\label{eq:pinset}
 \mathcal P(d)=\{a\in[0,1]:\text{there exists a non-decreasing stationary front}\}.
\end{equation}
For fixed $d>0$, the speed of a non-decreasing traveling front is continuous and monotone in $a\in(0,1)$ and is nonzero near both endpoints~\cite{Mallet-Paret1999,HoffmanMalletParet2010}. By symmetry, the speed vanishes at $a=1/2$. At $a=0$ and $a=1$, the stationary equation forces every bounded profile in $[0,1]$ to be concave and convex, respectively, and hence constant. Thus $\mathcal P(d)$ is the closed interval
\[
 \mathcal P(d)=[a^-(d),a^+(d)]\subset(0,1),\qquad
 a^-(d)=\min\mathcal P(d),\quad a^+(d)=\max\mathcal P(d).
\]
Fix $D>0$ and consider \eqref{eq:lattice} on the grid $x_i=i\varepsilon$ with mesh size $\varepsilon>0$ and $d=D/\varepsilon^2$. For smooth profiles, the formal continuum limit of the equation~\eqref{eq:lattice} as $\varepsilon\downarrow0$ is
\begin{equation}\label{eq:continuum-limit}
 \partial_t U=D\partial_{xx}U+g(U;a),\qquad x\in\R,\quad t>0.
\end{equation}
This partial differential equation is invariant under translations. For every $D>0$, it admits a stationary front if and only if $a=1/2$. The lattice equation retains integer translation symmetry, but stationary fronts persist for a range of $a$. This phenomenon is known as propagation failure or pinning.

Propagation failure in discrete systems has been studied since the work
of Keener~\cite{Keener1987}, who established blocking for weak coupling $d\ll1$
and propagation for sufficiently strong coupling $d\gg 1$ in models of excitable
cells. Mallet-Paret~\cite{Mallet-Paret1999} subsequently developed a
global theory of lattice traveling waves, including existence and
uniqueness of the wave speed.

For the cubic lattice Nagumo equation, analysis of the stationary recurrence~\cite{Keener1987} and comparison with explicit sub- and supersolutions~\cite{Hupkes2023} yield rigorous bounds on $a^\pm(d)$ for weak coupling. Formal asymptotic expansions and modulation theory yield approximations to these thresholds~\cite{Erneux1993,Comte2001,Bustamante2025}, but
these methods leave open whether $a^-(d)<a^+(d)$ for every $d>0$.

The pinning region also supports a wealth of stationary patterns.
For fixed $a\in(0,1)$ and period $m$, each of the $2^m$ periodic
arrangements of zeros and ones at $d=0$ continues to a stable
$m$-periodic equilibrium for sufficiently small $d>0$~\cite{HupkesEtAl2019Patterns}.
Even when propagation from zero to one is blocked, nonmonotone waves
can travel between a constant state and a nonconstant periodic
equilibrium~\cite{HupkesMorelliStehlik2019,HupkesEtAl2019Multichromatic}.

Both geometry and the choice of nonlinearity matter. Hoffman and
Mallet-Paret~\cite{HoffmanMalletParet2010} proved crystallographic pinning
in the horizontal and vertical directions of $\Z^2$ under a computable
generic condition on the bistability. In one dimension, Hupkes,
Pelinovsky and Sandstede~\cite{HupkesPelinovskySandstede2011} proved
the absence of propagation failure for normal families admitting
continuously translated stationary fronts. The example in~\cite{Pelinovsky2011}
was recently extended to a large class of smooth bistable
families~\cite{Hesoun2026collapseArxiv}. For a continuous piecewise-linear
bistability, Elmer~\cite{Elmer2006} described a countable set of diffusion
values at which the pinning interval collapses. Thus spatial discreteness
alone does not guarantee a pinning interval of positive width.
For the discontinuous McKean caricature, F\'ath~\cite{Fath1998} computed
the pinning interval explicitly and showed that it has positive width
for every $d>0$. Whether any smooth bistable family $g(u;a)$ has this
property has remained open.

Returning to the cubic lattice Nagumo equation \eqref{eq:lattice},
we view the stationary equation as a two-dimensional recursion for
$(u_{i-1},u_i)$. A front corresponds to an intersection of the unstable
manifold of $(0,0)$ with the stable manifold of $(1,1)$; see {\S}\ref{sec:curves} and Figure~\ref{fig:front-orbit} for a detailed illustration.
Exploiting the polynomial nature of the cubic, we can construct
entire parametrizations $\C\to\C^2$ of these two curves.
The key point is that the parametrizations of the real branches are
not unique, which is 
related to the fact that solutions to \eqref{eq:lattice}
only sample these curves on discrete subsets.

At $a=1/2$, an energy-minimizing front $u$ determines a discrete set of
intersections $(u_{i-1},u_i)$ indexed by $i\in\Z$. The main question
is whether the two curves can coincide along an arc through any of
these points.
We exclude this local coincidence to show that the
intersection associated with each balanced front is isolated. This is the crucial ingredient for our main persistence result.

\begin{theorem}[Positive pinning width; see \S\ref{sec:proof}]\label{thm:H}
For every $d>0$ there is $\epsilon\in(0,1/2)$ such that
\begin{equation}\label{eq:target}
 [1/2-\epsilon,1/2+\epsilon]\subseteq\mathcal P(d).
\end{equation}
In particular,
\begin{equation}\label{eq:edges}
 a^-(d)<\frac12<a^+(d).
\end{equation}
\end{theorem}

The radius $\epsilon$ may depend on $d$. We do not obtain a quantitative lower
bound. In addition, we do not assert that the intersection of the two manifolds at the balanced front is transverse. Since a tangency can disappear under perturbation, the isolation property above by itself does not ensure the persistence needed for Thm.~\ref{thm:H}. The
energy minimization supplies the additional information needed here.

Our approach is based on Ushiki's exclusion of common analytic arcs
between stable and unstable separatrices~\cite{Ushiki1980,Gelfreich2002}.
To facilitate Lean certification, we develop a self-contained proof
for our setting. We construct entire parametrizations of the stable
and unstable manifolds explicitly and use complex analysis to rule out
local coincidence.

Section~\ref{sec:proof} outlines the three main ingredients and combines
them to prove Theorem~\ref{thm:H}. Sections~\ref{app:minimum}--\ref{sec:persistence}
prove these three components in order. The general theorem of Ushiki is recalled in Appendix~\ref{app:optional}, where we also provide an alternative proof of the noncoincidence discussed above.

\paragraph{Supplementary material}
Lean certificates for all results in Sections~\ref{sec:intro}--\ref{sec:persistence} are collected in the project repository,
\url{https://github.com/hjhupkes/universal-pinning}. We do not supply a Lean certificate for the alternative construction in Appendix~\ref{app:optional} since it relies on extensive prerequisites.

\paragraph{Acknowledgments}
HJH acknowledges support from the Netherlands Organisation for Scientific Research (NWO) through grant 10.61686/NMHBE05119. 
The authors acknowledge the use of large language models (LLMs). The authors take full responsibility for the correctness of all statements, proofs, and conclusions.


\section{Proof of positive pinning width}\label{sec:proof}
Our proof of Theorem~\ref{thm:H} proceeds via three main steps:
\begin{enumerate}[label=\textup{(\roman*)}]
\item Show that \eqref{eq:lattice} 
at balance $a=1/2$ has an energy-minimizing stationary front.
\item Show that increasing stationary fronts at balance are isolated.
\item Show that an isolated energy-minimizing front yields stationary
fronts for every $a$ sufficiently close to $1/2$.
\end{enumerate}
In this section we outline the proof by formulating each of these three
steps as a proposition and showing how they combine to yield
Theorem~\ref{thm:H}. The detailed proofs follow in the same order.
Section~\ref{app:minimum} constructs a minimizing front,
Section~\ref{sec:curves} establishes isolation using the stable and
unstable manifolds, and Section~\ref{sec:persistence} uses isolation
and minimality to prove persistence as $a$ varies.

The stationary equation associated with \eqref{eq:lattice} is
\begin{equation}\label{eq:stationary}
 d(u_{i+1}-2u_i+u_{i-1})+g(u_i;a)=0,\qquad i\in\Z.
\end{equation}
At balance $a=1/2$, it is the Euler--Lagrange equation for the energy functional
\begin{equation}\label{eq:energy}
 \energy(u)=\sum_{i\in\Z}
 \left[\frac d2(u_{i+1}-u_i)^2+V(u_i)\right],\qquad
 V(s)=\frac14s^2(1-s)^2,\qquad V'(s)=-g(s;1/2).
\end{equation}
For a sequence $u$ with finite energy $\energy(u)<\infty$ and a finitely supported perturbation
$\eta:\Z\to\R$, the first variation is
\begin{equation}\label{eq:first-variation}
 \left.\frac{d}{dt}\energy(u+t\eta)\right|_{t=0}
 =\sum_{i\in\Z}
 \big[d(2u_i-u_{i-1}-u_{i+1})-g(u_i;1/2)\big]\eta_i.
\end{equation}
At an energy minimum this vanishes for every such $\eta$. Taking
$\eta=e^{(i)}$ at each site $i$, we recover \eqref{eq:stationary}
at $a=1/2$.

The admissible class for the minimization is
\[
 \mathcal{A}=\left\{u:\Z\to\R:
 \lim_{i\to-\infty}u_i=0,\quad
 \lim_{i\to+\infty}u_i=1,\quad \energy(u)<\infty\right\}.
\]
We call $u\in\mathcal{A}$ a \emph{minimizing front} if
$\energy(u)\leq\energy(v)$ for every $v\in\mathcal{A}$. Note that sequences $v\in\mathcal{A}$ need not be stationary or monotone, or even take values in $[0,1]$.

\begin{proposition}[A balanced minimum; see \S\ref{app:minimum}]\label{lem:minimizer}
For every $d>0$ there is a minimizing front $u^*$ which solves
\eqref{eq:stationary} at $a=1/2$, takes values in $(0,1)$, and is
strictly increasing.
\end{proposition}

To use this minimum away from $a=1/2$, we need to show that it is isolated among stationary states in a suitable sense. We use the following notion, which allows perturbations by sequences from $\ell^2=\ell^2(\Z)$ without a monotonicity constraint.

\begin{definition}[Stationary isolation]\label{def:stationary-isolation}
Fix $(a,d)\in\Omega$. A front $u$ solving
\eqref{eq:stationary} is \emph{isolated in $u+\ell^2$} if there is
$r>0$ such that every $w\in\ell^2$ with $\|w\|_2<r$ for which
$u+w$ solves \eqref{eq:stationary} at the same parameter pair $(a,d)$ satisfies $w=0$.
\end{definition}
The perturbed profile $u+w$ need not be monotone or take values in $[0,1]$.
Throughout, isolation of a front is understood in this sense.

\begin{proposition}[Balanced stationary isolation; see \S\ref{app:isolation}]\label{prop:balanced-isolation}
Let $d>0$, and let $u:\Z\to(0,1)$ be a strictly increasing solution
of \eqref{eq:stationary} at $a=1/2$ with limits \eqref{eq:int:limits}.
Then $u$ is isolated in $u+\ell^2$.
\end{proposition}

In particular, the minimizer from Proposition~\ref{lem:minimizer} is
isolated. The final ingredient turns an isolated minimum into stationary
fronts at nearby values of $a$.

\begin{proposition}[Persistence of an isolated minimum; see \S\ref{sec:persistence}]\label{lem:persistence}
Let $d>0$, let $u^*$ be a strictly increasing minimizing front solving
\eqref{eq:stationary} at $a=1/2$, and suppose $u^*$ is isolated in
$u^*+\ell^2$.
Then there is $\epsilon>0$ such that \eqref{eq:stationary} has a strictly
increasing solution with values in $(0,1)$ and limits \eqref{eq:int:limits}
for every $a$ with $|a-1/2|\leq\epsilon$.
\end{proposition}

\begin{proof}[Proof of Theorem~\ref{thm:H}]
Choose $u^*$ from Proposition~\ref{lem:minimizer}.
By Proposition~\ref{prop:balanced-isolation}, $u^*$ is isolated.
Proposition~\ref{lem:persistence} therefore implies \eqref{eq:target}. Comparing the endpoints
of the two intervals in \eqref{eq:target} proves \eqref{eq:edges}.
\end{proof}


\section{Existence of a minimizing front}\label{app:minimum}
This section proves Proposition~\ref{lem:minimizer}.
Integer translations preserve the energy~$\energy$, so a sequence of fronts can
converge pointwise to a constant as the transition drifts to infinity.
For a non-decreasing front, we can prevent this by requiring the
values at sites $i=0$ and $i=1$ to bracket $1/2$. We thus
minimize $\energy(u)$ first in the class of anchored connections
\[
 \mathcal{M}=\{u\in\mathcal{A}:
  0\leq u_i\leq u_{i+1}\leq1\ \text{for all }i\in\Z,\quad
  u_0\leq1/2\leq u_1\}.
\]
We deliberately use non-strict inequalities for the crossing condition, which allows for non-unique crossing locations. The benefit is that the
normalization is preserved under pointwise convergence. For the energy $\energy$ in \eqref{eq:energy}, set
\[
 m:=\inf_{u\in\mathcal{M}}\energy(u).
\]
The Heaviside step sequence $u_i=0$ for $i\leq0$ and $u_i=1$ for $i\geq1$ belongs to
$\mathcal{M}$ and has energy $d/2$, so $0\leq m\leq d/2$.
A \emph{minimizing sequence for $\energy$ on $\mathcal{M}$}
is a sequence $(u^{(j)})_{j\in\N}$ in $\mathcal{M}$ for which
$\energy(u^{(j)})\to m$ as $j\to\infty$. For instance, by the
definition of the infimum, we can choose each $u^{(j)}$ so that
$\energy(u^{(j)})<m+1/j$.

\begin{lemma}[Attainment of the minimum on $\mathcal{M}$]\label{lem:normalized-min}
Every minimizing sequence for $\energy$ on $\mathcal{M}$ has a
subsequence converging pointwise to some $u^*\in\mathcal{M}$ with
$\energy(u^*)=m$.
\end{lemma}
\begin{proof}
Let $(u^{(j)})_{j\in\N}$ be a minimizing sequence.
By compactness of $[0,1]$ and a diagonal argument over $\Z$, we may
pass to a subsequence for which $u^{(j)}_i\to u_i^*$ at every site $i$.
Passing to the limit in the defining inequalities, we obtain
$0\leq u_i^*\leq u_{i+1}^*\leq1$ and $u_0^*\leq1/2\leq u_1^*$.

For each $i$, the energy density
$E_i(u)=\tfrac d2(u_{i+1}-u_i)^2+V(u_i)$ is nonnegative and depends
continuously on both $u_i$ and $u_{i+1}$. Fatou's lemma therefore yields
\[
 \energy(u^*)=\sum_{i\in\Z}\lim_{j\to\infty} E_i(u^{(j)})
 \leq\liminf_{j\to\infty}\sum_{i\in\Z}E_i(u^{(j)})=m.
\]
By monotonicity and boundedness, the limits
\[
 \ell_-:=\lim_{i\to-\infty}u_i^*,\qquad
 \ell_+:=\lim_{i\to+\infty}u_i^*
\]
exist and satisfy $\ell_-\leq1/2\leq\ell_+$. Since
$\sum_i V(u_i^*)<\infty$, we have $V(u_i^*)\to0$ at both ends.
Thus $V(\ell_-)=V(\ell_+)=0$. The only zeros of $V$ are $0$ and $1$,
so $\ell_-=0$ and $\ell_+=1$. This proves $u^*\in\mathcal{M}$ and
hence $\energy(u^*)=m$.
\end{proof}

To obtain a minimizing front in the sense of Section~\ref{sec:proof},
we still have to compare $u^*$ with every competing $v\in\mathcal{A}$.
We first describe the sorting step for sequences taking values in $[0,1]$.

\begin{definition}[Sorted competitor]\label{def:sorted-competitor}
Let $v:\Z\to[0,1]$ and $N\in\N$. To form $\widehat v^{(N)}$, arrange the sequence 
\begin{equation}\label{eq:unsorted-list}
 0,\ v_{-N},\ldots,v_N,\ 1
\end{equation}
in non-decreasing order, keeping all repetitions. Place the sorted
entries at consecutive lattice sites so that the first entry greater than or equal to
$1/2$ lies at site $1$. Extend the sequence by zero to the left and
by one to the right.
\end{definition}

\begin{figure}[!t]
\centering
\begin{tikzpicture}[x=.82cm,y=2.65cm,>=stealth,font=\small,
  segment/.style={blue!70!black,line width=.9pt},
  crossing/.style={orange!80!black,line width=1.6pt}]
 \foreach \offset/\heading in {0/{Original sequence~\eqref{eq:unsorted-list}},8.8/{Sorted sequence $\widehat v^{(2)}$}}{
  \begin{scope}[shift={(\offset,0)}]
   \node at (3,1.18) {\heading};
   \fill[orange!13] (-.15,.35) rectangle (6.15,.60);
   \draw[black!45,densely dashed] (-.15,.5)--(6.15,.5);
   \draw[black!45,densely dotted] (-.15,1)--(6.15,1);   
   \foreach \level/\lab in {.5/{1/2},1/1}
     \node[left] at (-.1,\level) {$\lab$};
   \foreach \i in {0,...,6}
     \draw[black!15] (\i,0)--(\i,1);
   \draw[black!40] (-.15,0)--(6.15,0);
  \end{scope}
 }
 \draw[->,semithick] (6.52,.77)--node[above] {sort} (7.95,.77);
 \foreach \offset/\values in {0/{0/0,1/.2,2/.8,3/.35,4/.8,5/.6,6/1},
                              8.8/{0/.0,1/.2,2/.35,3/.6,4/.8,5/.8,6/1}}{
  \begin{scope}[shift={(\offset,0)}]
   \foreach \i/\val in \values { \coordinate (s\i) at (\i,\val); }
   \draw[segment] (s0)--(s1)--(s2)--(s3)--(s4)--(s5)--(s6);
   \ifdim\offset pt>0pt
     \draw[segment] (-.45, 0) -- (s0);
     \draw[segment] (s6) -- (6.45, 1);
   \fi
   
   \begin{scope}
    \clip (-.15,.35) rectangle (6.15,.60);
    \draw[crossing] (s0)--(s1)--(s2)--(s3)--(s4)--(s5)--(s6);
   \end{scope}
   \foreach \i in {1,...,5} \fill[blue!70!black] (s\i) circle (2.1pt);
   \foreach \i in {0,6} \draw[segment,fill=white] (s\i) circle (2.1pt);
  \end{scope}
 }
 \foreach \i in {0,...,6}{
   \node[anchor=base] at (\i,-.13) {$\the\numexpr\i-3\relax$};
   \node[anchor=base] at ({8.8+\i},-.13) {$\the\numexpr\i-2\relax$};
 }
 \node[anchor=base] at (6.65-.3,-.1+.06) {$i$};
 \node[anchor=base] at (15.45-.3,-.1+.06) {$i$};
\end{tikzpicture}
\caption{Sorting from Definition~\ref{def:sorted-competitor} for $N=2$. Both horizontal axes show the lattice index $i$. On the left, open circles mark the endpoints added at $i=-3$ and $i=3$. On the right, the first sorted value greater than or equal to $1/2$ lies at $i=1$.
The shaded gap between $\widehat v^{(2)}_0$ and $\widehat v^{(2)}_1$ is crossed three
times before sorting and once afterwards.}
\label{fig:sorting}
\end{figure}
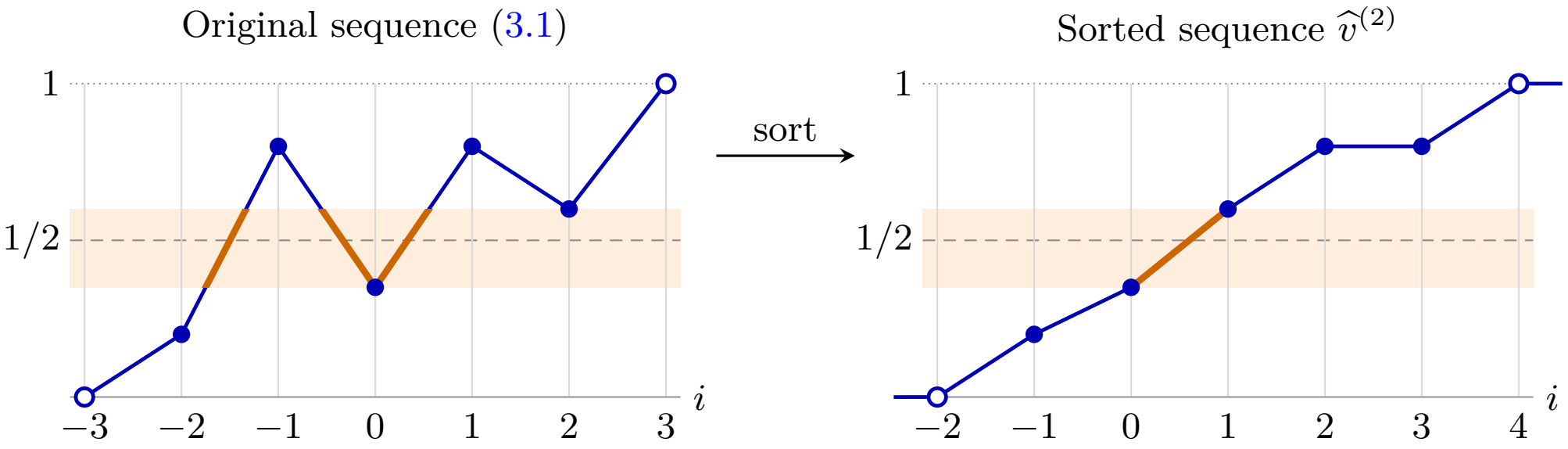

Sorting preserves the potential energy $\sum_{i=-N}^{N}V(v_i)$ because it permutes the entries and $V(0)=V(1)=0$. The sorted sequence crosses each positive gap between consecutive values exactly once, while the original sequence may cross it several times (Figure~\ref{fig:sorting}). Consequently, sorting can only decrease the sum of squared differences along the sequence with its endpoints included.

\begin{lemma}[Energy bounds for the sorted competitor]\label{lem:sorted-energy}
For $v$ and $\widehat v^{(N)}$ as in Definition~\ref{def:sorted-competitor},
we have $\widehat v^{(N)}\in\mathcal{M}$ together with the potential identity
\begin{equation}\label{eq:sorted-bounds:potential}
\begin{aligned}
 \sum_{i\in\Z}V(\widehat v_i^{(N)})&=\sum_{i=-N}^{N}V(v_i)
 \end{aligned}
\end{equation}
and the kinetic inequality
\begin{equation}\label{eq:sorted-bounds:kinetic}
\begin{aligned}
 \sum_{i\in\Z}(\widehat v_{i+1}^{(N)}-\widehat v_i^{(N)})^2
 &\leq v_{-N}^2+\sum_{i=-N}^{N-1}(v_{i+1}-v_i)^2+(1-v_N)^2.
\end{aligned}
\end{equation}
In particular, if $v\in\mathcal{A}$, then
\begin{equation}\label{eq:sorted-energy}
 \energy(\widehat v^{(N)})\leq
 \energy(v)+\frac d2\big[v_{-N}^2+(1-v_N)^2\big].
\end{equation}
\end{lemma}
\begin{proof}
By construction, $\widehat v^{(N)}$ is non-decreasing and satisfies
$\widehat v_0^{(N)}<1/2\leq \widehat v_1^{(N)}$. It is identically zero
far enough to the left and identically one far enough to the right.
Thus it has finite energy and belongs to $\mathcal{M}$. The potential
energy identity~\eqref{eq:sorted-bounds:potential} follows because sorting only permutes the entries
and $V(0)=V(1)=0$.

Consider any two consecutive entries $x,y$ of the original sequence
\eqref{eq:unsorted-list}. Set $a=\min\{x,y\}$ and $b=\max\{x,y\}$.
Since both values occur in the sorted sequence, the positive gaps between
them have total length $b-a$. Hence
\[
 (y-x)^2=(b-a)^2
 =\left(\sum_{a\leq \widehat v_i^{(N)}<\widehat v_{i+1}^{(N)}\leq b}
   (\widehat v_{i+1}^{(N)}-\widehat v_i^{(N)})\right)^2
 \geq\sum_{a\leq \widehat v_i^{(N)}<\widehat v_{i+1}^{(N)}\leq b}
   (\widehat v_{i+1}^{(N)}-\widehat v_i^{(N)})^2.
\]
The original sequence starts at zero and ends at one, so it crosses every
positive gap of $\widehat v^{(N)}$ at least once. Summing over all
consecutive pairs therefore yields the kinetic inequality
\eqref{eq:sorted-bounds:kinetic}, with $v_{-N}^2$ and $(1-v_N)^2$ coming from
the first and last steps. Combining \eqref{eq:energy},
\eqref{eq:sorted-bounds:potential}, 
and \eqref{eq:sorted-bounds:kinetic} proves \eqref{eq:sorted-energy}.
\end{proof}

For any competitor $v\in\mathcal{A}$, let $\tilde v:\Z\to[0,1]$ be its
coordinatewise projection onto $[0,1]$
\begin{equation}\label{eq:v:projection}
    \tilde{v}_i=\begin{cases}
    0 & \text{if } v_i<0,\\
    v_i & \text{if } 0\leq v_i\leq 1,\\
    1 & \text{if } v_i>1.
\end{cases}    
\end{equation}
Since
$\energy(\tilde v)\leq\energy(v)$, we can compare $u^*$
with $v$ by applying \eqref{eq:sorted-energy} to $\tilde v$ and
letting $N\to\infty$.

\begin{lemma}[The unrestricted minimum]\label{lem:unrestricted-min}
If $u^*\in\mathcal{M}$ satisfies $\energy(u^*)=m$, then
$\energy(u^*)\leq\energy(v)$ for every $v\in\mathcal{A}$.
\end{lemma}
\begin{proof}
Take any $v\in\mathcal{A}$ and consider the projection $\tilde v:\Z\to[0,1]$ from~\eqref{eq:v:projection}. The projection $\tilde v$ preserves the limits \eqref{eq:int:limits}.
The distance $|\tilde v_{i+1}-\tilde v_i|$ is the length of the part
of the interval between $v_i$ and $v_{i+1}$ that lies in $[0,1]$.
Hence $|\tilde v_{i+1}-\tilde v_i|\leq |v_{i+1}-v_i|$.
Also, $V(\tilde v_i)\leq V(v_i)$ since $V\geq0$ and $V(0)=V(1)=0$.
Thus $\energy(\tilde v)\leq\energy(v)<\infty$ by
\eqref{eq:energy}, so $\tilde v\in\mathcal{A}$. It therefore suffices
to consider competitors with $0\leq v_i\leq1$.

For each $N\in\N$, we use the minimality of $u^*$ on $\mathcal{M}$
and Lemma~\ref{lem:sorted-energy} to obtain
\[
 \energy(u^*)\leq\energy(\widehat v^{(N)})
 \leq\energy(v)+\frac d2\big[v_{-N}^2+(1-v_N)^2\big].
\]
The last two squares tend to zero by \eqref{eq:int:limits}. Hence
$u^*$ minimizes $\energy$ over $\mathcal{A}$.
\end{proof}

\begin{proof}[Proof of Proposition~\ref{lem:minimizer}]
Choose $u^*\in\mathcal{M}$ as in Lemma~\ref{lem:normalized-min}. By Lemma~\ref{lem:unrestricted-min}, it is a minimizing front, so we
can vary any single site in either direction.
By \eqref{eq:first-variation}, $u^*$ solves \eqref{eq:stationary} at
$a=1/2$. Consider the differences $\delta_i=u_{i+1}^*-u_i^*\geq0$. If $\delta_i=0$,
subtracting the equations~\eqref{eq:stationary} at $i$ and $i+1$ yields $d(\delta_{i-1}+\delta_{i+1})=0$. It follows that $\delta_{i-1}=\delta_{i+1}=0$, and iteration contradicts the distinct end limits. Thus $u^*$ is strictly increasing and takes values in $(0,1)$.
\end{proof}


\section{Invariant manifolds and stationary isolation}\label{sec:curves}

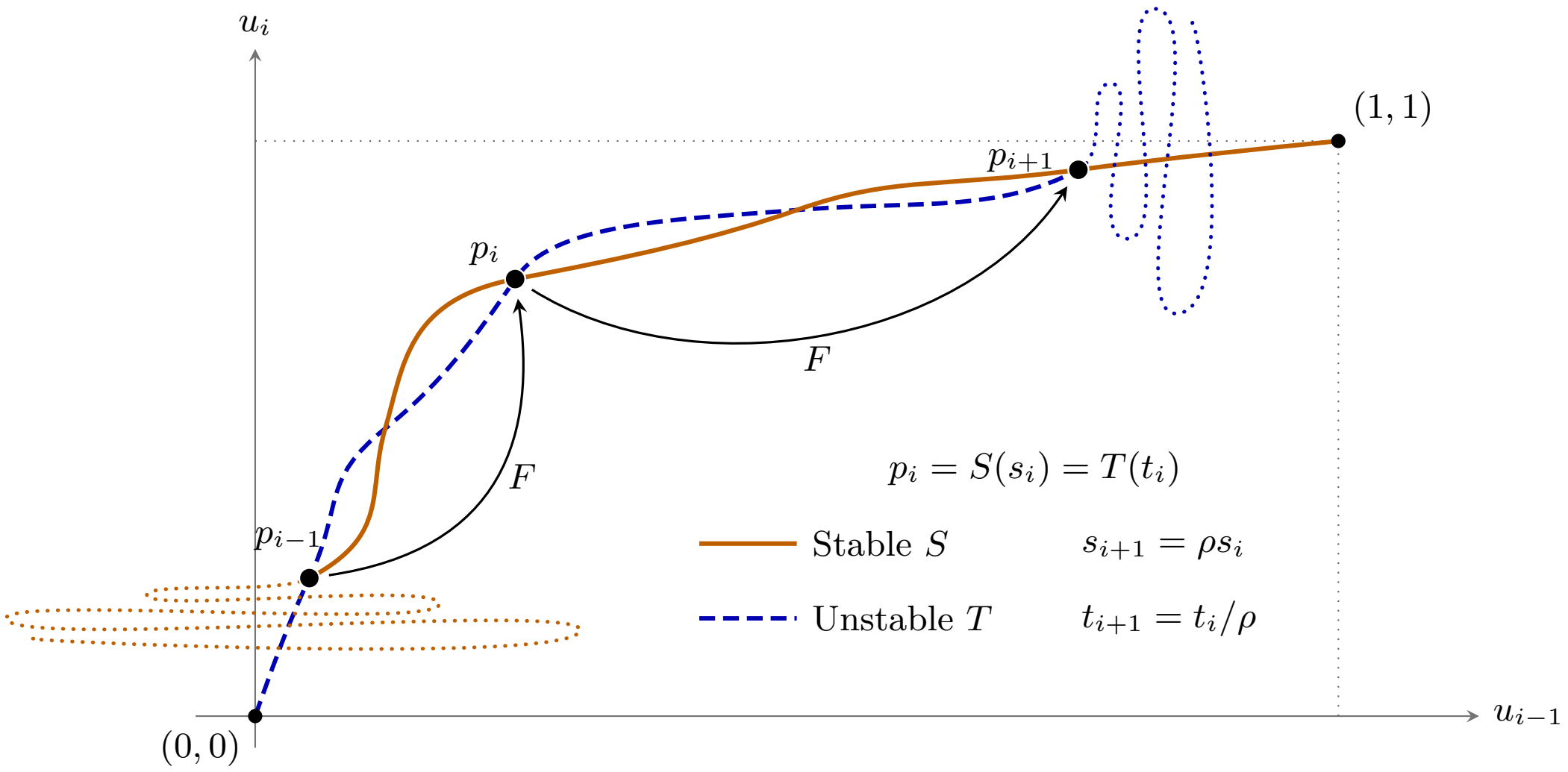
\begin{figure}[!t]
\begin{tikzpicture}[x=9.6cm,y=5.1cm,>=stealth,font=\small,
  unstable/.style={draw=blue!70!black,line width=1.1pt,
    dash pattern=on 4pt off 2pt},
  stable/.style={draw=orange!75!black,line width=1.15pt},
  excursion/.style={line width=.95pt,line cap=round,dash pattern=on 0pt off 2.5pt},
  iterate/.style={->,semithick,shorten <=5pt,shorten >=5pt}]
 \coordinate (A) at (.05,.24);
 \coordinate (B) at (.24,.76);
 \coordinate (C) at (.76,.95);
 \draw[->,black!55] (-.055,0)--(1.13,0) node[right,black] {$u_{i-1}$};
 \draw[->,black!55] (0,-.055)--(0,1.16) node[above,black] {$u_i$};\draw[dotted,black!60] (0,1)--(1,1) (1,0)--(1,1);
 \def\frontbranch{(0,0)
   .. controls (.013,.069) and (.029,.156) .. (.05,.24)
   .. controls (.082,.368) and (.06,.41) .. (.12,.50)
   .. controls (.168,.572) and (.202,.653) .. (.24,.76)
   .. controls (.276,.861) and (.392,.863) .. (.50,.88)
   .. controls (.61,.897) and (.684,.874) .. (.76,.95)}
 \draw[unstable] \frontbranch;
 \draw[stable,x={(0,-5.1cm)},y={(-9.6cm,0)},shift={(-1,-1)}] \frontbranch;
 \def\frontexcursion{(.76,.95)
   .. controls (.79,.98) and (.765,1.10) .. (.79,1.10)
   .. controls (.82,1.10) and (.765,.83) .. (.805,.83)
   .. controls (.85,.83) and (.79,1.23) .. (.83,1.23)
   .. controls (.885,1.23) and (.80,.70) .. (.85,.70)
   .. controls (.915,.70) and (.865,1.27) .. (.865,1.2)
   }
 \draw[unstable,excursion] \frontexcursion;
 \draw[stable,excursion,x={(0,-5.1cm)},y={(-9.6cm,0)},shift={(-1,-1)}] \frontexcursion;
 \draw[iterate] (A) .. controls (.23,.29) and (.26,.49) ..
    node[midway,right] {$F$} (B);
 \draw[iterate] (B) .. controls (.40,.57) and (.65,.64) ..
    node[midway,below] {$F$} (C);
 \fill (0,0) circle (1.8pt) node[below left] {$(0,0)$};
 \fill (1,1) circle (1.8pt) node[above right] {$(1,1)$};
 \foreach \pt in {A,B,C}
   \filldraw[fill=black,draw=white,line width=.45pt] (\pt) circle (2.55pt);
 \node[label={[xshift=-.18cm, yshift=-.0cm]$p_{i-1}$}] at (A) {};
 \node[above left] at (B) {$p_i$};
 \node[label={[xshift=-.5cm, yshift=-.27cm]$p_{i+1}$}] at (C) {};
 \def\labelShift{.04}
 \node at (.68+\labelShift,.43) {$p_i=S(s_i)=T(t_i)$};
 \draw[stable] (.37+\labelShift,.30)--(.46+\labelShift,.30) node[right,black] {Stable $S$};
 \node[anchor=base west] at (.71+\labelShift,.285) {$s_{i+1}=\rho s_i$};
 \draw[unstable] (.37+\labelShift,.17)--(.46+\labelShift,.17) node[right,black] {Unstable $T$};
 \node[anchor=base west] at (.71+\labelShift,.155) {$t_{i+1}=t_i/\rho$};
\end{tikzpicture}
\caption{Three iterates of a stationary front (schematic). Each step
of $F$ scales the parameter on the stable curve of $(1,1)$ by $\rho$
and the parameter on the unstable curve of $(0,0)$ by $\rho^{-1}$. The dotted continuations
illustrate excursions of each manifold between successive orbit points
as those points approach the opposite equilibrium.
}

\label{fig:front-orbit}
\end{figure}

To prove Proposition~\ref{prop:balanced-isolation}, we view a stationary
front as an orbit in the $(u_{i-1}, u_i)$-plane. At $a=1/2$, the stationary problem \eqref{eq:stationary} can be written as
\[
    u_{i+1}=2u_i-u_{i-1}-h^2 g(u_i;1/2),\qquad h=d^{-1/2}.
\]
Thus the pairs $p_i=(u_{i-1},u_i)$ satisfy the two-dimensional recursion
$p_{i+1}=F(p_i)$, where
\begin{equation}\label{eq:map}
 \begin{aligned}
 F(\xi_1,\xi_2)&=\big(\xi_2,2\xi_2-\xi_1-h^2g(\xi_2;1/2)\big),\\
 F^{-1}(\xi_1,\xi_2)&=\big(2\xi_1-\xi_2-h^2g(\xi_1;1/2),\xi_1\big).
 \end{aligned}
\end{equation}
Since $p_i\to(0,0)$ as $i\to-\infty$ and $p_i\to(1,1)$ as
$i\to+\infty$, every $p_i$ lies on both the unstable manifold of
$(0,0)$ and the stable manifold of $(1,1)$. These manifolds are
curves in the real plane. A front samples their intersections at
discrete iterates of $F$, as illustrated in Figure~\ref{fig:front-orbit}.

The question is whether the two curves can coincide along an arc
through one of these points, as they do for the specially constructed smooth bistabilities from~\cite{Hesoun2026collapseArxiv, HupkesPelinovskySandstede2011, Pelinovsky2011}. We construct entire parametrizations of
the curves and use them to exclude such local coincidence.

\subsection{Construction of the entire parametrizations}\label{app:entire}
We first show how an intersection of the stable and unstable curves
generates a stationary solution. We then construct parametrizations
of both curves that extend to the whole complex plane.

At $(0,0)$ and $(1,1)$, the eigenvalues of the Jacobian matrix $DF$ are $\rho$ and
$\rho^{-1}$, where 
\begin{equation}\label{eq:parameters}
 \rho=e^{-\delta}\in(0,1),\text{ with}\quad\delta=2\arsinh\frac{h}{2\sqrt2},\text{ i.e. }
  h^2=4(\cosh\delta-1).
\end{equation}
We seek parametrizations $S,T$ of the stable and unstable curves
for which $F$ rescales the parameters by the fixed factors $\rho,\rho^{-1}$; 
see Figure~\ref{fig:front-orbit}. In particular, we require
\begin{equation}\label{eq:pathway-dynamics}
 F S(s)=S(\rho s),\qquad F T(t)=T(\rho^{-1}t),\qquad
 S(0)=(1,1),\quad T(0)=(0,0).
\end{equation}

\begin{lemma}[Dynamics on the stable and unstable curves]\label{lem:curve-dynamics}
Suppose $S,T:\R\to\R^2$ are continuous and satisfy
\eqref{eq:pathway-dynamics}. Then for all $s,t\in\R$,
\[
 F^i S(s)\longrightarrow(1,1),\qquad
 F^{-i}T(t)\longrightarrow(0,0)\qquad\text{as }i\to\infty.
\]
Each intersection $p_0=S(s_0)=T(t_0)$ generates a solution of \eqref{eq:stationary} with $a=1/2$ and limits \eqref{eq:int:limits}.
Its consecutive pairs are given by
\begin{equation}\label{eq:intersection-orbit}
 p_i=(u_{i-1},u_i)=S(\rho^i s_0)=T(\rho^{-i}t_0),\qquad i\in\Z.
\end{equation}
\end{lemma}
\begin{proof}
Since $F$ is invertible, we can iterate \eqref{eq:pathway-dynamics} in
both directions to obtain $F^i S(s)=S(\rho^i s)$ and
$F^{-i} T(t)=T(\rho^i t)$ for every $i\in\Z$. The two limits follow
from continuity at zero and $0<\rho<1$.

At an intersection, set $p_i=F^i p_0$ and let $u_i$ be its second
coordinate. By \eqref{eq:map}, the first coordinate of $p_i$ is
$u_{i-1}$ and the second coordinate of $p_{i+1}$ is
$2u_i-u_{i-1}-h^2 g(u_i;1/2)$. Thus $u$ solves the stationary
equation with limits \eqref{eq:int:limits}.
\end{proof}

We now regard $F$ in \eqref{eq:map} as a polynomial automorphism of
$\C^2$. To construct the unstable curve~$T$, write its second component
as a formal power series with real coefficients,
\begin{equation}\label{eq:power:series}
 Q(t)=\sum_{k\geq1}q_k t^k,\qquad q_1=1,\quad t\in\C.
\end{equation}
Since $F$ shifts the second coordinate into the first, the relation
$F T(\rho t)=T(t)$ forces the first component of $T(t)$ to be $Q(\rho t)$.
Reversing the lattice and replacing $u$ by $1-u$ then leads to the
stable curve $S$. We thus seek parametrizations of the form
\begin{equation}\label{eq:pathway-curves}
 S(s)=\big(1-Q(s),1-Q(\rho s)\big),\qquad
 T(t)=\big(Q(\rho t),Q(t)\big).
\end{equation}
Matching coefficients in the second component of $F T(t)=T(\rho^{-1}t)$
and using \eqref{eq:parameters}, we obtain
\begin{equation}\label{eq:recurrence}
 q_k=\beta_k\left([q^3]_k-\frac32[q^2]_k\right),\qquad
 \beta_k=\frac{2(\cosh\delta-1)}{\cosh(k\delta)-\cosh\delta}>0,
 \qquad k\geq2,
\end{equation}
where
\[
 [q^m]_k:=[t^k]Q(t)^m
 =\sum_{\substack{j_1,\ldots,j_m\geq1\\j_1+\cdots+j_m=k}}
 q_{j_1}\cdots q_{j_m}.
\]
For $m=2,3$, this sum involves only $q_1,\ldots,q_{k-1}$, so
\eqref{eq:recurrence} determines the coefficients successively.

\begin{lemma}[Entire parametrizations]\label{lem:entire-curves}
The series $Q$ converges on $\C$ and defines an entire function that
is real on the real axis. It satisfies $Q(0)=0$, $Q'(0)=1$ and
\begin{equation}\label{eq:functional}
 Q(\rho^{-1}s)-2Q(s)+Q(\rho s)+h^2g(Q(s);1/2)=0.
\end{equation}
The maps $S,T:\C\to\C^2$ in \eqref{eq:pathway-curves} are entire
and satisfy \eqref{eq:pathway-dynamics} for all complex parameters.
They are injective, with $S'(s)\ne(0,0)$ and $T'(t)\ne(0,0)$ for
all $s,t\in\C$.
Neither curve contains the opposite fixed point, i.e.,
$(0,0)\notin S(\C)$ and $(1,1)\notin T(\C)$.
\end{lemma}
\begin{proof}
For $k\geq2$, we have
$0<\beta_k\leq\beta_2=1/(\cosh\delta+1/2)<2/3$.
By the analytic implicit function theorem, there is a power series $A$
near zero satisfying $A=s+A^2+\tfrac23A^3$ and $A(0)=0$.
Its coefficients $[s^k]A$ are nonnegative. Since
$\tfrac32\beta_k\leq1$ and $\beta_k\leq\tfrac23$, induction in
\eqref{eq:recurrence} shows that $|q_k|\leq[s^k]A$.
Thus $Q$ converges in a disk $\mathcal D$ of positive radius about zero.
The coefficient comparison above now proves \eqref{eq:functional}
whenever $\rho^{-1} s$, $s$ and $\rho s$ lie in $\mathcal D$.

If $Q$ is defined in $|s|<R$, the formula
\[
 Q(s)=2Q(\rho s)-Q(\rho^2s)-h^2g(Q(\rho s);1/2)
\]
extends it to $|s|<\rho^{-1} R$. By \eqref{eq:functional}, the definitions
agree on $|s|<R$. Iterating this extension produces an entire function
satisfying \eqref{eq:functional}. Its coefficients are real, and its
normalization follows from $q_1=1$.

The identities \eqref{eq:pathway-dynamics} follow from
\eqref{eq:functional} and $g(1-u;1/2)=-g(u;1/2)$. Since
$S'(0)=(-1,-\rho)$ and $T'(0)=(\rho,1)$, both curves are locally
injective at zero. If $S(s)=S(\sigma)$, then applying $F^i$ yields
$S(\rho^i s)=S(\rho^i \sigma)$. For large $i$, both parameters lie in the
neighborhood of injectivity, so $s=\sigma$. The same argument with $F^{-i}$
proves injectivity of $T$.

Differentiating $F(S(s))=S(\rho s)$ and $F^{-1}(T(t))=T(\rho t)$
from \eqref{eq:pathway-dynamics}, we obtain
\[
 DF(S(s))S'(s)=\rho S'(\rho s),\qquad
 D(F^{-1})(T(t))T'(t)=\rho T'(\rho t).
\]
If $S'(s)=0$, the first identity implies $S'(\rho^i s)=0$ for every
$i\geq1$. Letting $i\to\infty$ yields $S'(0)=0$, contradicting
$S'(0)=(-1,-\rho)$. The second identity likewise rules out $T'(t)=0$
since $T'(0)=(\rho,1)$.

Finally, if $S(s)=(0,0)$, then $S(\rho^i s)=F^i(0,0)=(0,0)$ for
every $i$, whereas $S(\rho^i s)\to S(0)=(1,1)$. Similarly, if
$T(t)=(1,1)$, then $T(\rho^i t)=F^{-i}(1,1)=(1,1)$ for every $i$,
contradicting the limit $T(\rho^i t)\to T(0)=(0,0)$.
\end{proof}

By Lemmas~\ref{lem:curve-dynamics} and~\ref{lem:entire-curves}, the
solution associated with a real intersection $S(s_0)=T(t_0)$ has the
explicit form
\[
 u_i=1-Q(\rho^{i+1}s_0)=Q(\rho^{-i}t_0),\qquad i\in\Z.
\]
Conversely, we show in \S\ref{app:isolation} that every stationary
solution with limits \eqref{eq:int:limits} arises from such an intersection.

\subsection{Exclusion of local coincidence}\label{app:no-common}
The scaling laws \eqref{eq:pathway-dynamics} turn a single intersection
$S(s_0)=T(t_0)$ into the sequence \eqref{eq:intersection-orbit}. We show now that such intersections cannot be extended to an analytic arc.
We collect all parameters $s$ at which the curves coincide locally in the set
\begin{equation}\label{eq:overlap-set}
 U:=\bigcup\big\{V\subset\C\text{ open}:
 S|_V=T\circ \hol_V\text{ for some holomorphic }\hol_V:V\to\C\big\}.
\end{equation}
We prove that $U=\varnothing$. If the curves coincided on even one
open disk of parameters, the scaling laws and the maximum modulus
principle would force $S(s)=T(1/(cs))$ for some $c\ne0$ and every
$s\ne0$. This would make the nonconstant entire map $S$ bounded at
infinity, contradicting Liouville's theorem.

\begin{lemma}[Local coincidence]\label{lem:local-coincidence}
The set $U$ is open, $0\notin U$, and there is a unique holomorphic
map $\hol:U\to\C\setminus\{0\}$ such that $S=T\circ \hol$ on $U$.
It satisfies the equivariance relations
\begin{equation}\label{eq:overlap-scaling}
 \rho U=U,\qquad \hol(\rho s)=\rho^{-1}\hol(s),\qquad s\in U.
\end{equation}
Suppose that $(s_j,t_j)\to(s_*,t_*)$ in $\C^2$, the $s_j$ are distinct,
and $S(s_j)=T(t_j)$ for every $j$. Then $s_*\in U$ and $\hol(s_*)=t_*$.
In particular,
\begin{equation}\label{eq:overlap-escape}
 |\hol(s)|\longrightarrow\infty
 \qquad\text{as }s\in U\text{ tends to any }s_*\in\partial U.
\end{equation}
\end{lemma}
\begin{proof}
The set $U$ is open by \eqref{eq:overlap-set}. Since $T$
is injective by Lemma~\ref{lem:entire-curves}, the maps $\hol_V$ agree
on overlaps and define a unique holomorphic map $\hol$ on $U$.
We have $0\notin U$ since $S(0)=(1,1)\notin T(\C)$, and $\hol$ never
vanishes since $T(0)=(0,0)\notin S(\C)$.

Applying $F$ and $F^{-1}$ to $S(s)=T(\hol(s))$ and using
\eqref{eq:pathway-dynamics}, we find
\[
 S(\rho s)=T(\rho^{-1}\hol(s)),\qquad S(\rho^{-1}s)=T(\rho \hol(s)),
 \qquad s\in U.
\]
These identities define holomorphic changes of parameter on $\rho U$
and $\rho^{-1}U$, respectively. Both sets are therefore contained in
$U$, so $\rho U=U$. The formula for $\hol$ in \eqref{eq:overlap-scaling}
now follows from the injectivity of $T$.

Now consider a sequence of intersections as in the statement.
By continuity, $S(s_*)=T(t_*)$. Since $T'(t_*)\ne0$,
some component $T_i$ has $T_i'(t_*)\ne0$. Let $\psi$ be its local
holomorphic inverse with $\psi(T_i(t_*))=t_*$. On a small disk about
$s_*$, we can thus define $\widetilde \hol(s)=\psi(S_i(s))$. For all sufficiently large $j$, the parameter $t_j$ lies in the
neighborhood where $\psi$ inverts $T_i$, so
$\widetilde \hol(s_j)=\psi(T_i(t_j))=t_j$. Thus $S$ and
$T\circ\widetilde \hol$ agree at the distinct points $s_j$ accumulating
at the center of the disk. By the identity theorem applied to each
component, $S=T\circ\widetilde \hol$ throughout the disk.
Hence $s_*\in U$ and $\hol(s_*)=\widetilde \hol(s_*)=t_*$.

Finally, if \eqref{eq:overlap-escape} failed at $s_*\in\partial U$,
we could choose distinct $s_j\in U$ tending to $s_*$ with $\hol(s_j)$
bounded. After passing to a subsequence, we may assume that
$\hol(s_j)\to t_*\in\C$. The preceding argument with $t_j=\hol(s_j)$ would
then imply $s_*\in U$, contradicting $s_*\in\partial U$ since $U$ is open.
\end{proof}

The boundary behavior in \eqref{eq:overlap-escape} allows us to
extend $1/\hol$ continuously by zero at the boundary. We use the scaling law to show
that if $U$ is nonempty, then $|1/(s\hol(s))|$ attains its maximum in $U$.

\begin{lemma}[Balanced no-coincidence]\label{thm:balanced-no-common}
For every $h>0$, there is no nonempty open set $V\subset\C$ admitting a
holomorphic map $\hol_V:V\to\C$ such that
\[
 S(s)=T(\hol_V(s))\quad\text{for all }s\in V,
\]
where $S,T$ are defined in \eqref{eq:pathway-curves}.
\end{lemma}
\begin{proof}
Suppose such a $V$ exists. Then $U$ in Lemma~\ref{lem:local-coincidence} contains $V$ and is nonempty. Set $J=1/\hol$ on $U$ and $J=0$ elsewhere.
By \eqref{eq:overlap-escape}, $J$ is continuous on $\C$, and by \eqref{eq:overlap-scaling}, $J(\rho s)=\rho J(s)$ for all $s\in\C$. Hence $J(s)/s$ is invariant under $s\mapsto\rho s$. Every nonzero
$s$ can be scaled by an integer power of $\rho$ into the compact annulus $1\leq|s|\leq\rho^{-1}$, so $|J(s)/s|$ attains a positive global maximum there.

Let $c$ be the value of $J(s)/s$ at a maximizer. Every point where $J(s)/s=c$ lies in $U$ since $c\ne0$. Near each such point the quotient is holomorphic, so the maximum modulus principle makes it locally constant. Thus the level set $\{s\ne0:J(s)/s=c\}$ is open
in the punctured plane and is closed there by continuity. Since the punctured plane is connected, $J(s)=cs$ for all $s\ne0$ and hence $U=\C\setminus\{0\}$.

We obtain $S(s)=T((cs)^{-1})$ for $s\ne0$. Thus $S(s)\to T(0)$ as $|s|\to\infty$. Liouville's theorem makes $S$ constant, contradicting $S(0)\ne T(0)$.
\end{proof}

\subsection{Identification of the lattice tails}\label{app:isolation}
We prove that each stationary front $u$ of~\eqref{eq:lattice} with $a=1/2$ is isolated among
stationary solutions in $u+\ell^2$. Its left tail lies on the local unstable manifold parametrized by $T$, and its right tail on the local stable manifold parametrized by $S$. Iterating $F$ from the left tail
to the right yields an intersection of the two curves. If distinct
stationary solutions approached $u$, their intersection parameters would
converge to those of $u$. By Lemma~\ref{lem:local-coincidence}, the
curves would then coincide locally, contrary to \S\ref{app:no-common}.

We start by constructing the local unstable manifold at $(0,0)$. We write $\psi$ for the local real-analytic inverse of the power series $Q$ from~\eqref{eq:power:series} at zero, which exists since $Q'(0)=q_1= 1$.

\begin{lemma}[Local unstable manifold at the origin]\label{lem:local-unstable}
There exists $0<\varepsilon\leq1/8$ such that for each
$\nu\in(-\varepsilon,\varepsilon)$ there is a unique sequence
$(v_i)_{i\leq0}$ in $[-1/8,1/8]$ solving
\eqref{eq:stationary} at $a = 1/2$ for $i\leq-1$ with $v_0=\nu$
and $v_i\to0$ as $i\to-\infty$. It is given by 
\[
 (v_{-1},v_0)=T(\psi(\nu)),\qquad v_{-i}=Q(\rho^i\psi(\nu)),\quad i\geq0
 .
\]
\end{lemma}
\begin{proof}
Choose $0<\varepsilon\leq1/8$ so small that for $|\nu|<\varepsilon$
the values $Q(\rho^i\psi(\nu))$, $i\geq0$, are defined and lie
in $[-1/8,1/8]$. This is possible since $0<\rho<1$ and
$Q(0)=\psi(0)=0$. The sequence $v$ has $v_0=\nu$, tends to
zero as $i\to-\infty$ and solves the recurrence~\eqref{eq:stationary} by
\eqref{eq:functional}. From \eqref{eq:pathway-curves} we get
$(v_{-1},v_0)=T(\psi(\nu))$.

For uniqueness, let $\tilde v$ be another such sequence. If $w=v-\tilde v$ takes a positive value, it attains a positive maximum
at some $i\leq-1$ since $w_0=0$ and $w_i\to0$ as $i\to-\infty$.
Subtracting the stationary equations for $v_i$ and $\tilde{v}_i$ at this site $i$ yields
\[
 d(w_{i+1}-2w_i+w_{i-1})=g(\tilde v_i;1/2)-g(v_i;1/2)>0
\]
since $g(\cdot;1/2)$ is strictly decreasing on $[-1/8,1/8]$. This
contradicts maximality since $w_i<\frac{w_{i-1}+w_{i+1}}{2}$. Interchanging the sequences rules out negative
values of $w$ as well, so $v=\tilde v$.
\end{proof}

\begin{figure}[!t]
\centering
\begin{tikzpicture}[>=stealth,font=\small,
  axis/.style={->,black!55,thin},
  guide/.style={densely dotted,black!70,semithick},
  continuation/.style={line width=1.15pt,line cap=round,dash pattern=on 0pt off 4pt},
  unstable/.style={blue!70!black},
  stable/.style={orange!75!black},
  decoration = {snake, pre length=60pt, post length=60pt }]
 \coordinate (P) at (.95,2.1);
 \coordinate (Q) at (8.7,2.1);
 \draw[axis] (-.55,0)--(3.2,0) node[right,black] {$\xi_1$};
 \draw[axis] (0,-.55)--(0,3.75) node[above,black] {$\xi_2$};
 \draw[guide] (0,2.1)--(P)--(.95,0);
 \draw (0,2.1) node[left] {$u_L$} ++(-.06,0)--++(.12,0);
 \draw (.95,0) node[below] {$u_{L-1}$} ++(0,-.06)--++(0,.12);
 \draw[unstable,line width=1.15pt,dash pattern=on 4pt off 2pt] (-.16,-.54)
    .. controls (-.11,-.36) and (-.06,-.18) .. (0,0)
    .. controls (.24,.72) and (.54,1.4) .. (P)
    .. controls (1.22,2.56) and (1.55,3.02) .. (1.94,3.46)
    node[right,xshift=4pt] {$\xi_1=\gamma(\xi_2)$};
 \draw[unstable,continuation] (-.16,-.54)
    .. controls (-.21,-.72) and (-.25,-.90) .. (-.28,-1.08);
 \draw[unstable,continuation] (1.94,3.46)
    .. controls (2.14,3.69) and (2.36,3.91) .. (2.60,4.12)
    node[right] {$T$};
 \fill (0,0) circle (1.7pt) node[below left,xshift=-4pt] {$(0,0)$};
 \draw[axis] (7.05,3.05)--(11.65,3.05) node[right,black] {$\xi_1$};
 \draw[axis] (10.8,-.4)--(10.8,3.85) node[above,black] {$\xi_2$};
 \draw[guide] (8.7,3.05)--(Q)--(10.8,2.1);
 \draw (8.7,3.05) node[above] {$u_R$} ++(0,-.06)--++(0,.12);
 \draw (10.8,2.1) node[right] {$u_{R+1}$} ++(-.06,0)--++(.12,0);
 \draw[stable,line width=1.15pt]
    (7.34,1.11) .. controls (7.78,1.5) and (8.24,1.83) .. (Q)
    .. controls (9.4,2.51) and (10.08,2.81) .. (10.8,3.05)
    .. controls (10.98,3.11) and (11.16,3.16) .. (11.34,3.21);
 \draw[stable,continuation] (7.34,1.11)
    .. controls (7.11,.91) and (6.89,.69) .. (6.68,.45)
    node[left] {$S$};
 \draw[stable,continuation] (11.34,3.21)
    .. controls (11.52,3.26) and (11.70,3.30) .. (11.88,3.33);
 \node[stable,below right] at (7.26,1.04) {$\xi_2=1-\gamma(1-\xi_1)$};
 \fill (10.8,3.05) circle (1.7pt) node[above left] {$(1,1)$};
 \draw[->,semithick,shorten <=20pt,shorten >=20pt,decorate] (P)--(Q)
   node[midway,above] {$F^M$};
 \node[above right] at (1.16,2.1) {$T(\psi(u_L))$};
 \node[above left] at (8.63,2.1) {$T(t)=S(s)$};
 \node[align=left] at (4.85,1.28)
    {$t=\rho^{-M}\psi(u_L)$\\[3pt]$s=\psi(1-u_R)$};
 \foreach \pt in {P,Q}
   \filldraw[fill=black,draw=white,line width=.45pt] (\pt) circle (2.55pt);
\end{tikzpicture}
\caption{Local coordinates on the unstable curve at $(0,0)$ and the
stable curve at $(1,1)$ (schematic). After $M=R-L+1$ steps, the two
descriptions give the same pair $(u_R,u_{R+1})$.}
\label{fig:tail-coordinates}
\end{figure}
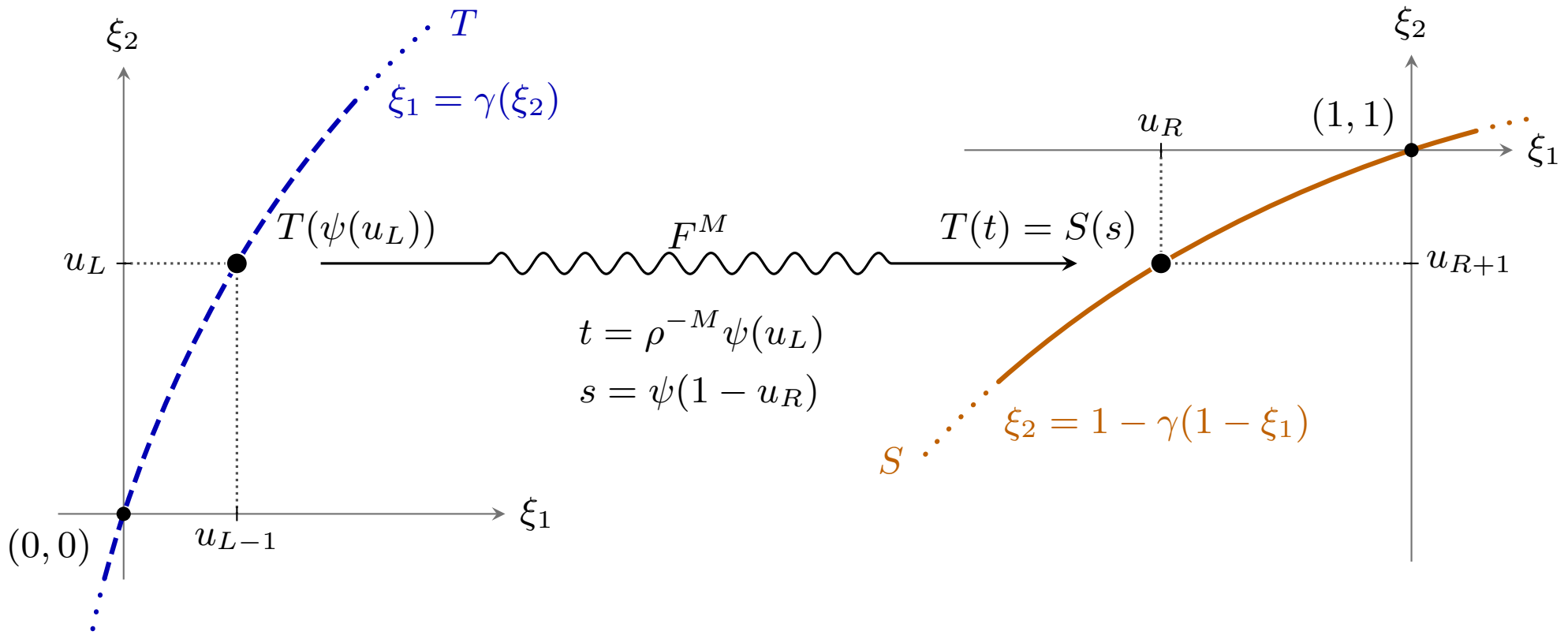

To describe the local stable manifold at $(1,1)$, we reverse the
lattice and replace $u$ by $1-u$. Put
$\gamma(s)=Q(\rho\psi(s))$ and choose sites $L$ and $R$ far into
the left and right tails of a stationary front $u$, respectively.
Near $(0,0)$, the local unstable manifold is the graph $\xi_1=\gamma(\xi_2)$,
so $u_L$ determines $(u_{L-1},u_L)$. Near $(1,1)$, the local stable
manifold is the graph $\xi_2=1-\gamma(1-\xi_1)$, so $u_R$ determines
$(u_R,u_{R+1})$. The following result and Figure~\ref{fig:tail-coordinates} show how iteration
of $F$ brings the two points together.

\begin{lemma}[Stationary fronts as intersections]\label{lem:tail-intersection}
Let $\varepsilon$ be as in Lemma~\ref{lem:local-unstable}.
Let $u$ solve \eqref{eq:stationary} at $a=1/2$ with limits
\eqref{eq:int:limits}, and let $L,R\in\Z$ be such that $L\leq R$ and 
\[
 |u_{L-i}|<\varepsilon,\qquad |1-u_{R+i}|<\varepsilon,
 \qquad i\geq0.
\]
Then, with $M=R-L+1$,
\begin{equation}\label{eq:core-pair}
 (u_R,u_{R+1})=T\big(\rho^{-M}\psi(u_L)\big)
             =S\big(\psi(1-u_R)\big).
\end{equation}
\end{lemma}
\begin{proof}
Apply Lemma~\ref{lem:local-unstable} to $v_m=u_{L+m}$ and to
$v_m=1-u_{R-m}$ for $m\leq0$. The latter solves the same recurrence
since $g(1-s;1/2)=-g(s;1/2)$. We obtain
\begin{equation}\label{eq:captured-tails}
 u_{L-i}=Q(\rho^i\psi(u_L)),\qquad
 1-u_{R+i}=Q(\rho^i\psi(1-u_R)),\qquad i\geq0.
\end{equation}
Thus $(u_{L-1},u_L)=T(\psi(u_L))$ and
$(u_R,u_{R+1})=S(\psi(1-u_R))$. Since $F^M$ maps the first pair to
the second, \eqref{eq:core-pair} follows from \eqref{eq:pathway-dynamics}.
\end{proof}

For fixed $L,R$, the intersection parameters $t$ and $s$ in
Figure~\ref{fig:tail-coordinates} depend continuously on $u_L$ and
$u_R$, respectively. Thus a convergent sequence of distinct stationary
solutions yields $(s_j,t_j)\to(s_*,t_*)$ with distinct $s_j$.
Since $S(s_j)=T(t_j)$, Lemma~\ref{lem:local-coincidence} gives $s_*\in U$.

\begin{lemma}[Accumulation implies local coincidence]\label{lem:accumulation}
Let $u$ solve \eqref{eq:stationary} at $a=1/2$ with limits
\eqref{eq:int:limits}. Consider a sequence $(w^{(j)})_{j\in\N}$ in
$\ell^2\setminus\{0\}$ that has $\|w^{(j)}\|_2\to0$ as $j\to\infty$
and for which each $u^{(j)}=u+w^{(j)}$ also solves \eqref{eq:stationary} at $a=1/2$.
Then there is a nonempty open set $V\subset\C$ and a
holomorphic map $\hol_V:V\to\C$ such that
\[
 S(s)=T(\hol_V(s))\quad\text{for all }s\in V.
\]
\end{lemma}
\begin{proof}
Choose $L\leq R$ so that the tail bounds in
Lemma~\ref{lem:tail-intersection} hold for $u$ with $\varepsilon/2$. Since the norms $\|w^{(j)}\|_2$ are positive and tend to zero, we may pass to a subsequence on which they decrease strictly and are less than $\varepsilon/2$. In particular, the sequences $u^{(j)}$ are distinct. The bound  $\|w^{(j)}\|_\infty\leq\|w^{(j)}\|_2$ ensures that the
tail bounds hold for every $u^{(j)}$ with the same $L,R$. Each $w^{(j)}$ tends to zero at both ends, and we can apply Lemma~\ref{lem:tail-intersection}.

Writing $M=R-L+1$, we obtain from \eqref{eq:core-pair}
\[
 S(s_j)=(u^{(j)}_R,u^{(j)}_{R+1})=T(t_j),\qquad
 s_j=\psi(1-u^{(j)}_R),\quad t_j=\rho^{-M}\psi(u^{(j)}_L).
\]
By continuity of $\psi$,
\[
 (s_j,t_j)\longrightarrow (s_*,t_*):=
 \big(\psi(1-u_R),\rho^{-M}\psi(u_L)\big).
\]
The entries $s_j$ are distinct. Indeed, two solutions with the same parameter $s_j$ agree at sites $R$ and $R+1$, which determine the entire stationary sequence in both directions. By Lemma~\ref{lem:local-coincidence}, $s_*\in U$ and $\hol(s_*)=t_*$. On an open neighborhood $V\subset U$ of $s_*$ we may therefore take $\hol_V=\hol|_V$.
\end{proof}

\begin{proof}[Proof of Proposition~\ref{prop:balanced-isolation}]
If $u$ were not isolated, then by Definition~\ref{def:stationary-isolation}
we could choose for each $j\in\N$ a stationary solution $u+w^{(j)}$
at balance with $0<\|w^{(j)}\|_2<1/j$.
By Lemma~\ref{lem:accumulation}, $S=T\circ \hol_V$ on some nonempty
open set $V$ for a holomorphic map $\hol_V$. This contradicts
Lemma~\ref{thm:balanced-no-common}.
\end{proof}


\section{Persistence of the minimum}\label{sec:persistence}
To prove Proposition~\ref{lem:persistence}, we use the implicit function
theorem to reduce the stationary problem~\eqref{eq:stationary} to at most one scalar equation. When such an equation remains, we use isolation to show that the reduced energy has a strict minimum at balance $a=1/2$. This minimum persists as $a$ varies and corresponds to a solution of the reduced problem.

Fix $d>0$ and let $u^*$ be a minimizing front at balance $a=1/2$.
As $a$ varies near $1/2$, we seek other stationary solutions close
to $u^*$. Write $a=1/2+\alpha$ and $u=u^*+w$ with
$w\in\ell^2$. Denoting $(\Delta_\Z v)_i=v_{i+1}-2v_i+v_{i-1}$,
we can write \eqref{eq:stationary} as $\mathcal G(w;\alpha)=0$ in
$\ell^2$, where the map $\mathcal G:\ell^2\times\R\to\ell^2$ is given by
\begin{equation}\label{eq:analyticmap}
 \mathcal G(w;\alpha)=-d\Delta_\Z(u^*+w)+V'(u^*+w)
                 +\alpha(u^*+w)(1-u^*-w).
\end{equation}
Since $u^*$ solves \eqref{eq:stationary} with $a=1/2$, $\mathcal G(0;0)=0$. The map $\mathcal G$ is the gradient in $w$ of the relative energy
\begin{equation}\label{eq:relativeenergy}
 \renergy(w;\alpha)=\energy(u^*+w)-\energy(u^*)
 +\alpha\sum_{i\in\Z}\big[B(u_i^*+w_i)-B(u_i^*)\big],
 \qquad B(s)=\frac{s^2}{2}-\frac{s^3}{3}.
\end{equation}
Indeed, finite energy implies that $(u_{i+1}^*-u_i^*)_i\in\ell^2$ and $u^*(1-u^*)\in\ell^2$. Thus the linear terms in the expansion of \eqref{eq:relativeenergy} converge absolutely by the Cauchy--Schwarz inequality. The higher powers of $w$ are summable since $\|w\|_\infty\leq\|w\|_2$. These expansions define continuous polynomials, so $\renergy$ is analytic with gradient \eqref{eq:analyticmap} in $w$. In particular, $u^*+w$ has finite energy, and $w_i\to0$ at both ends. Hence $u^*+w\in\mathcal{A}$ for every $w\in\ell^2$. By minimality of $u^*$, we have $\renergy(w;0)\geq\renergy(0;0)$.

The linear part of $\mathcal G(w;0)$ at $w=0$ is $Hw$, where
\[
 H=D_w\mathcal G(0;0)=-d\Delta_\Z+V''(u^*).
\]
Thus $H$ is the Hessian of $\renergy(\cdot;0)$ at the minimum.
The dimension of $\ker H$ determines how much of the stationary
equation we can solve by the implicit function theorem.

\begin{lemma}[The Hessian at balance]\label{lem:pin-hessian}
Let $d>0$ and let $u^*:\Z\to\R$ satisfy \eqref{eq:int:limits}. Then
the operator $H$ is bounded and self-adjoint on $\ell^2$.
Its kernel $K=\ker H$ has dimension at most one, and
$H:K^\perp\to K^\perp$ has a bounded inverse.
If $u^*$ is a minimizing front, then $H$ is also nonnegative.
\end{lemma}
\begin{proof}
Since $u^*$ is bounded, $H$ is bounded and self-adjoint.
The operator
$H_0=-d\Delta_\Z+\tfrac12 I$ satisfies
\[
 \langle H_0v,v\rangle
 =d\sum_{i\in\Z}(v_{i+1}-v_i)^2+\tfrac12\|v\|_2^2
\]
and is therefore invertible. Since $V''(u_i^*)\to1/2$ at both ends,
the diagonal operator $H-H_0$ is a norm limit of finite-rank
truncations and thus compact. Therefore $H$ is Fredholm. Its range $\mathrm{rng}\ H$ is closed and, by
self-adjointness, $\mathrm{rng}\ H=K^\perp$. The restriction to $K^\perp$
is consequently a bounded bijection with bounded inverse.

Let us show $\dim K\leq 1$. For $u,v\in K$, the recurrence $Hu=Hv=0$ implies that the discrete Wronskian is constant, i.e.,
\[
 W_i:=u_iv_{i+1}-u_{i+1}v_i=W_{i-1}.
\]
Since $u_i,v_i\to0$ as $i\to+\infty$, we get $W_i\equiv0$. If $u\ne0$, choose $i$ with $u_i\ne0$. Then $v$ agrees with
$(v_i/u_i)u$ at $i$ and $i+1$. The recurrence determines all other
values in both directions, proving $\dim K\leq1$.

Finally, if $u^*$ is a minimizing front, then $t\mapsto\renergy(tv;0)$ has a minimum at zero for every
$v\in\ell^2$. Its second derivative there is $\langle Hv,v\rangle\geq0$.
\end{proof}

If $\ker H=\{0\}$, $H$ is invertible and we can apply the implicit function theorem directly.

\begin{lemma}[Trivial kernel]\label{lem:pin-trivial}
Suppose $\ker H=\{0\}$. Then, for some $\eta>0$, there is an analytic map $w:(-\eta,\eta)\to\ell^2$ with $w(0)=0$ and
$\mathcal G(w(\alpha);\alpha)=0$. Every solution near $(0,0)$ lies on this branch.
\end{lemma}
\begin{proof}
By Lemma~\ref{lem:pin-hessian}, $H$ is invertible on $\ell^2$. The claim follows from the analytic implicit function theorem since $\mathcal G(0;0)=0$.
\end{proof}

Suppose now that $K=\ker H$ is one-dimensional. Choose a unit vector  $\phi$ spanning $K$ and let $P$ be the orthogonal projection onto $K^\perp$. Writing $w=s\phi+y$ with $s\in\R$ and $y\in K^\perp$, we split the stationary equation $\mathcal G(w;\alpha)=0$ into \begin{align}
 P\mathcal G(s\phi+y;\alpha)&=0,\label{eq:pin-range}\\
 \langle\mathcal G(s\phi+y;\alpha),\phi\rangle&=0.\label{eq:pin-scalar}
\end{align}

We first solve \eqref{eq:pin-range} for $y$ with $s$ and $\alpha$ as parameters. Substitution into \eqref{eq:pin-scalar} then leaves a single equation for $s$ at each fixed $\alpha$.

\begin{lemma}[Lyapunov--Schmidt reduction]\label{lem:pin-reduction}
Suppose $\dim K=1$. Near $(s,\alpha)=(0,0)$, there is an analytic map $y(s;\alpha)\in K^\perp$ with $y(0;0)=\partial_s y(0;0)=0$ that solves \eqref{eq:pin-range}. Set
\[
 w(s;\alpha)=s\phi+y(s;\alpha),\qquad
 e(s;\alpha)=\renergy(w(s;\alpha);\alpha).
\]
Then
\begin{equation}\label{eq:pin-reduced}
 \mathcal G(w(s;\alpha);\alpha)=G(s;\alpha)\phi,\qquad
 G(s;\alpha)=\partial_s e(s;\alpha).
\end{equation}
The functions $e$ and $G$ are analytic, and at balance
\[
    e(s;0)\geq e(0;0),\qquad G(0;0)=\partial_s G(0;0)=0.
\]
All nearby solutions of $\mathcal G(w;\alpha)=0$ are obtained by taking $w=w(s;\alpha)$ with $G(s;\alpha)=0$.
\end{lemma}
\begin{proof}
At $(s,y,\alpha)=(0,0,0)$, the left-hand side of \eqref{eq:pin-range}
vanishes and its derivative in $y$ is $H|_{K^\perp}$. This restriction
is invertible by Lemma~\ref{lem:pin-hessian}. The analytic implicit
function theorem provides a locally unique solution $y(s;\alpha)$ with
$y(0;0)=0$. Differentiating \eqref{eq:pin-range} in $s$ at the origin
yields
\[
 0=PH\big(\phi+\partial_s y(0;0)\big)=H\partial_s y(0;0),
\]
so $\partial_s y(0;0)=0$.

By \eqref{eq:pin-range}, $\mathcal G(w(s;\alpha);\alpha)$ lies in $K$.
Since $\partial_s y(s;\alpha)\in K^\perp$, the chain rule implies
\[
 \partial_s e(s;\alpha)
 =\langle\mathcal G(w(s;\alpha);\alpha),\phi+\partial_s y(s;\alpha)\rangle
 =\langle\mathcal G(w(s;\alpha);\alpha),\phi\rangle.
\]
This proves \eqref{eq:pin-reduced}. Local uniqueness in
\eqref{eq:pin-range} ensures that every nearby solution arises this way.
Analyticity follows by composition and differentiation. Since $u^*$
minimizes the energy, $e(s;0)\geq e(0;0)$. Moreover, $G(0;0)=0$
because $\mathcal G(0;0)=0$. Differentiating in $s$ and using
$\partial_s w(0;0)=\phi$, we obtain
$\partial_s G(0;0)=\langle H\phi,\phi\rangle=0$.
\end{proof}

\begin{figure}[!t]
\centering
\begin{tikzpicture}[>=stealth,font=\small,
  guide/.style={densely dotted,black!55},
  level/.style={black!65,dashed,thin},
  gap/.style={<->,black!75,thin},
  minimum/.style={draw=white,fill=black,line width=.45pt}]
 \foreach \offset/\tilt/\ink/\param/\heading in
   {0/0/green!60!black/0/{At balance},
    7.5/.6655/red!80!black/\alpha/{After perturbation}}{
  \begin{scope}[xshift=\offset cm,x=2.52cm,y=1.75cm]
   \node at (0,1.98) {\heading\quad $e(s;\param)$};
   \draw[->,black!60] (-1.18,-.56)--(1.22,-.56) node[right,black] {$s$};
   \draw[level] (-1.1,0)--(1.1,0);
   \draw[guide] (0,0)--(0,-.56) node[below,black] {$0$};
   \foreach \i/\lab in {-1/{-r},1/r}{
    \draw[guide] (\i,0)--(\i,-.56) node[below,black] {$\lab$};
    \draw[guide] (\i,{1+\tilt*\i})--({1.1*\i},{1+\tilt*\i});
    \draw[gap] ({1.1*\i},0)--({1.1*\i},{1+\tilt*\i});
   }
   \draw[\ink,line width=1.2pt] plot[domain=-1:1,samples=81]
      (\x,{(\x)^4+\tilt*(\x)});
   \foreach \i in {-1,1}
     \fill[\ink] (\i,{1+\tilt*\i}) circle (2.1pt);
  \end{scope}
 }
 \begin{scope}[x=2.52cm,y=1.75cm]
  \filldraw[minimum] (0,0) circle (2.6pt);
  \node[above] at (0,.05) {$e(0;0)$};
 \end{scope}
 \begin{scope}[xshift=7.5cm,x=2.52cm,y=1.75cm]
  \draw[guide] (-.55,-.27452)--(-.55,-.56)
    node[below,black] {$s_\alpha$};
  \filldraw[minimum] (-.55,-.27452) circle (2.6pt);
  \draw[fill=white,semithick] (0,0) circle (2.1pt);
  \node[above left] at (.03,.04) {$e(0;\alpha)$};
 \end{scope}
\end{tikzpicture}
\caption{Minimizing the reduced energy, illustrated for
$e(s;\alpha)=s^4/4+\alpha s$. The arrows show the energy gaps between the endpoints $s=\pm r$ and the value at $s=0$ (dashed line). Both gaps remain positive for small $|\alpha|$, so the minimum $s_\alpha$ lies in $(-r,r)$ (see Lemma~\ref{lem:pin-nearby}).}
\label{fig:reduced-minimum}
\end{figure}
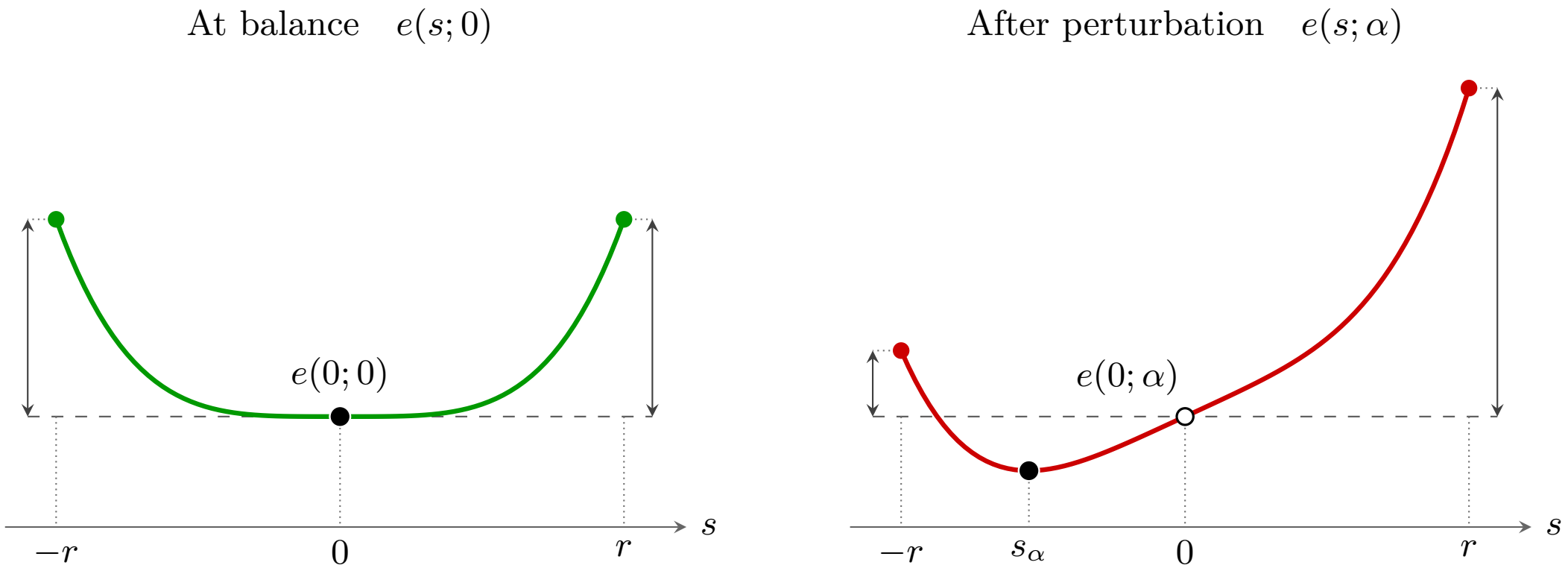

Since $\partial_s G(0;0)=0$, the implicit function theorem does not directly solve $G(s;\alpha)=0$ for $s$. We use $G(s;\alpha)=\partial_s e(s;\alpha)$ and minimize $e(\cdot;\alpha)$ on a fixed interval $[-r,r]$. As Figure~\ref{fig:reduced-minimum} illustrates, the minimum of $e(s;\alpha)$ can move away from zero, but it stays in the interior as long as both endpoint values exceed $e(0;\alpha)$.

\begin{lemma}[Solving the reduced equation]\label{lem:pin-nearby}
In the setting of Lemma~\ref{lem:pin-reduction}, suppose that $u^*$
is isolated at $a=1/2$ in the sense of
Definition~\ref{def:stationary-isolation}. For every $\varrho>0$, there
are $r,\eta>0$ such that for each $\alpha$ with $|\alpha|\leq\eta$, the function
$e(\cdot;\alpha)$ attains its minimum on $[-r,r]$ at an interior
point $s_\alpha$. In particular,
\[
 G(s_\alpha;\alpha)=0,\qquad \|w(s_\alpha;\alpha)\|_2<\varrho.
\]
\end{lemma}
\begin{proof}
Let $\delta>0$ be an isolation radius for $u^*$. Since $w$ is continuous and $w(0;0)=0$, choose $r,\eta>0$ so small that $\|w(s;\alpha)\|_2<\min\{\varrho,\delta\}$ whenever $|s|\leq r$
and $|\alpha|\leq\eta$.

At balance $\alpha=0$, minimality implies $e(s;0)\geq e(0;0)$. By
\eqref{eq:relativeenergy}, equality would make $u^*+w(s;0)$ a
minimizing front and hence stationary.
Isolation then forces $w(s;0)=0$, so $s=\langle w(s;0),\phi\rangle=0$.
Thus the inequality is strict at both endpoints. Keeping $r$ fixed
and decreasing $\eta$ if necessary, we obtain by continuity
\[
 e(0;\alpha)<\min\{e(-r;\alpha),e(r;\alpha)\}
 \qquad \text{for all }|\alpha|\leq\eta.
\]
Thus $e(\cdot;\alpha)$ attains its minimum on the compact interval
$[-r,r]$ at some $s_\alpha\in(-r,r)$. At this point
$G(s_\alpha;\alpha)=\partial_s e(s_\alpha;\alpha)=0$.
\end{proof}

It remains to show that the nearby stationary solutions take values
in $(0,1)$ and are strictly increasing. We first establish the bounds
by a maximum principle. On a finite central interval, closeness to $u^*$ preserves
strict increase. On the tails, where the increments of $u^*$ tend to
zero, we use the sign of $g(\cdot;a)$ in \eqref{eq:stationary} to prove
positivity of the increments.

\begin{lemma}[Strict increase of nearby solutions]\label{lem:pin-increase}
Let $d>0$ and let $u^*:\Z\to\R$ be strictly increasing with limits
\eqref{eq:int:limits}. There is $\varrho>0$ such that if $w\in\ell^2$,
$\|w\|_2<\varrho$ and
$u=u^*+w$ solves \eqref{eq:stationary} for $1/4<a<3/4$, then $u$
is strictly increasing and takes values in $(0,1)$.
\end{lemma}
\begin{proof}
Since $w\in\ell^2$, $u$ has limits \eqref{eq:int:limits}.
A negative value would force $u$ to attain a negative minimum, where $\Delta_\Z u_i\geq0$ and $g(u_i;a)>0$,
contrary to \eqref{eq:stationary}. A maximum above one is excluded similarly. If $u_i$ equals zero or one, the equation forces both neighbors to equal $u_i$, contradicting the end limits by iteration.

Choose $N\geq1$ with $u^*_{-N}<1/4$ and $u^*_N>3/4$.
Since $u^*$ is strictly increasing and $\|w\|_\infty\leq\|w\|_2$, we can choose $\varrho>0$ so small that
\[
 u_i<1/4\quad(i\leq-N),\qquad u_i>3/4\quad(i\geq N),
 \qquad u_{i+1}>u_i\quad(-N\leq i<N)
\]
whenever $\|w\|_2<\varrho$. Indeed, only finitely many positive increments of $u^*$ enter the last condition. Rewriting~\eqref{eq:stationary}, we find that the increments $\delta_i=u_{i+1}-u_i$ satisfy
\[
 d(\delta_i-\delta_{i-1})=-g(u_i;a).
\]
The right-hand side is positive for $i\leq-N$ and negative for $i\geq N$. Since $\delta_i\to0$ at both ends, the increments increase strictly from zero on the left and decrease strictly to zero on the right. Hence all increments are positive and $u$ is strictly increasing.
\end{proof}

\begin{proof}[Proof of Proposition~\ref{lem:persistence}]
Take $\varrho$ from Lemma~\ref{lem:pin-increase}. By
Lemma~\ref{lem:pin-hessian}, $\dim\ker H$ is zero or one.
In the first case, the branch in Lemma~\ref{lem:pin-trivial} is continuous at $\alpha=0$, so we can choose $\eta>0$ such that $\mathcal G(w;\alpha)=0$ has a solution with $\|w\|_2<\varrho$ for every $\alpha$ with $|\alpha|\leq\eta$. In the second case, the same conclusion
follows from Lemma~\ref{lem:pin-nearby} and \eqref{eq:pin-reduced}. Set $\epsilon=\min\{\eta,1/8\}$. For $|a-1/2|\leq\epsilon$, we thus obtain a stationary solution $u=u^*+w$ with $\|w\|_2<\varrho$. It has limits \eqref{eq:int:limits} since $w\in\ell^2$, and by
Lemma~\ref{lem:pin-increase} it is strictly increasing with values in $(0,1)$.
\end{proof}

\appendix
\section{An alternative proof of stationary isolation}\label{app:optional}

An alternative proof of Proposition~\ref{prop:balanced-isolation}
at $a=1/2$ relies on Ushiki's theorem, reproduced in
\cite[Section~7, Theorem~4]{Gelfreich2002}. See also \cite{Ushiki1980}.

A map $F:\C^2\to\C^2$ is \emph{holomorphic} if near each point both
components admit convergent power series in the two complex variables.
It is a \emph{biholomorphic automorphism} if, in addition, it is
bijective and its inverse is holomorphic. A fixed point $p$ of $F$
is a \emph{hyperbolic saddle} if the eigenvalues of $DF(p)$ satisfy
$0<|\lambda_s|<1<|\lambda_u|$. Its stable and unstable separatrices
are the one-dimensional complex invariant curves whose points tend to
$p$ under forward and backward iteration, respectively. Two separatrices
share a \emph{nonconstant analytic arc} if both contain the image of
a nonconstant holomorphic map from an open disk in $\C$ into $\C^2$.

\begin{theorem}[Ushiki]\label{thm:ushiki}
Let $F:\C^2\to\C^2$ be a biholomorphic automorphism and let $p,q$ be
hyperbolic saddle fixed points. A stable separatrix of $p$ and an unstable
separatrix of $q$ have no common nonconstant analytic arc.
In particular, if local parametrizations $S$ and $T$ of these curves
satisfy $S(s_0)=T(t_0)\notin\{p,q\}$, then $(s_0,t_0)$ is the only
solution of $S(s)=T(t)$ in some neighborhood of $(s_0,t_0)$.
This holds even if the curves are tangent there.
\end{theorem}
\begin{proof}[Alternative proof of Proposition~\ref{prop:balanced-isolation}]
Both $F$ and $F^{-1}$ in \eqref{eq:map} are polynomial maps, so $F$
is a biholomorphic automorphism. At each of the fixed points $(0,0)$
and $(1,1)$, the eigenvalues are $\rho$ and $\rho^{-1}$.
By Lemma~\ref{lem:entire-curves}, $S$ parametrizes the stable
separatrix of $(1,1)$ and $T$ the unstable separatrix of $(0,0)$.
Theorem~\ref{thm:ushiki} thus excludes a common analytic arc, as
required in Lemma~\ref{thm:balanced-no-common}. Isolation in
$u+\ell^2$ now follows from Lemma~\ref{lem:accumulation}.
\end{proof}


{
\footnotesize
\begin{thebibliography}{000}

\bibitem{Bustamante2025}
J.~F. {Bustamante-Casta{\~n}eda} and G. {Cruz-Pacheco} (2025), Propagation
  Failure for Traveling Fronts of the {{Nagumo}} Equation on a Lattice.
\newblock {\em Wave Motion} {\bf 134}, 103483.

\bibitem{Comte2001}
J.~C. Comte, S. Morfu and P. Marqui{\'e} (2001), Propagation Failure in
  Discrete Bistable Reaction-Diffusion Systems: {{Theory}} and Experiments.
\newblock {\em Phys. Rev. E} {\bf 64}(2), 027102.

\bibitem{Elmer2006}
C.~E. Elmer (2006), Finding stationary fronts for a discrete {Nagumo} and wave
  equation; construction.
\newblock {\em Physica D: Nonlinear Phenomena} {\bf 218}(1), 11--23.

\bibitem{Erneux1993}
T. Erneux and G. Nicolis (1993), Propagating Waves in Discrete Bistable
  Reaction-Diffusion Systems.
\newblock {\em Physica D: Nonlinear Phenomena} {\bf 67}(1-3), 237--244.

\bibitem{Fath1998}
G. F{\'a}th (1998), Propagation Failure of Traveling Waves in a Discrete
  Bistable Medium.
\newblock {\em Physica D: Nonlinear Phenomena} {\bf 116}(1-2), 176--190.

\bibitem{Gelfreich2002}
V. Gelfreich (2002), Numerics and Exponential Smallness.
\newblock In: B. Fiedler (ed.): {\em Handbook of Dynamical Systems}, Vol.~2.
\newblock Amsterdam: North-Holland, Chapt.~6, pp. 265--312.

\bibitem{Hesoun2026collapseArxiv}
J. Hesoun, P. Stehlík and J. Volek (2026), Collapse of propagation failure and
  explicit traveling waves for bistable lattice equations.
\newblock https://arxiv.org/abs/2611.37696.

\bibitem{HoffmanMalletParet2010}
A. Hoffman and J. {Mallet-Paret} (2010), Universality of Crystallographic
  Pinning.
\newblock {\em Journal of Dynamics and Differential Equations} {\bf 22}(2),
  79--119.

\bibitem{Hupkes2023}
H.~J. Hupkes, M. Juki{\'c}, P. Stehl{\'i}k and V. {\v S}v{\'i}gler (2023),
  Propagation {{Reversal}} for {{Bistable Differential Equations}} on
  {{Trees}}.
\newblock {\em SIAM J. Appl. Dyn. Syst.} {\bf 22}(3), 1906--1944.

\bibitem{HupkesMorelliStehlik2019}
H.~J. Hupkes, L. Morelli and P. Stehl{\'i}k (2019), Bichromatic travelling
  waves for lattice {Nagumo} equations.
\newblock {\em SIAM J. Appl. Dyn. Syst.} {\bf 18}(2), 973--1014.

\bibitem{HupkesEtAl2019Patterns}
H.~J. Hupkes, L. Morelli, P. Stehl{\'i}k and V. {\v S}v{\'i}gler (2019),
  Counting and ordering periodic stationary solutions of lattice {Nagumo}
  equations.
\newblock {\em Appl. Math. Lett.} {\bf 98}, 398--405.

\bibitem{HupkesEtAl2019Multichromatic}
H.~J. Hupkes, L. Morelli, P. Stehl{\'i}k and V. {\v S}v{\'i}gler (2019),
  Multichromatic travelling waves for lattice {Nagumo} equations.
\newblock {\em Appl. Math. Comput.} {\bf 361}, 430--452.

\bibitem{HupkesPelinovskySandstede2011}
H.~J. Hupkes, D.~E. Pelinovsky and B. Sandstede (2011), Propagation Failure in
  the Discrete Nagumo Equation.
\newblock {\em Proceedings of the American Mathematical Society} {\bf 139}(10),
  3537--3551.

\bibitem{Keener1987}
J.~P. Keener (1987), Propagation and Its Failure in Coupled Systems of Discrete
  Excitable Cells.
\newblock {\em SIAM Journal on Applied Mathematics} {\bf 47}(3), 556--572.

\bibitem{Mallet-Paret1999}
J. {Mallet-Paret} (1999), The Global Structure of Traveling Waves in Spatially
  Discrete Dynamical Systems.
\newblock {\em Journal of Dynamics and Differential Equations} {\bf 11}(1),
  49--127.

\bibitem{Pelinovsky2011}
D. Pelinovsky (2011), Traveling {{Monotonic Fronts}} in the {{Discrete Nagumo
  Equation}}.
\newblock {\em J Dyn Diff Equat} {\bf 23}(1), 167--183.

\bibitem{Ushiki1980}
S. Ushiki (1980), Sur les liaisons-cols des syst\`emes dynamiques analytiques.
\newblock {\em Comptes Rendus de l'Acad\'emie des Sciences de Paris, S\'erie A}
  {\bf 291}(7), 447--449.

\end{thebibliography}
}
\end{document}